\documentclass[a4paper]{elsarticle}
\usepackage{amsmath,amssymb}
\usepackage{amsthm}
\usepackage{xcolor}
\usepackage{hyperref}

\usepackage[
  a4paper,
  textwidth=16cm,
  textheight=23cm,
  centering
]{geometry}
\newtheorem{theorem}{Theorem}
\newtheorem{proposition}{Proposition}[section]
\newtheorem{corollary}{Corollary}[section]

\newtheorem{conjecture}{Conjecture}

\theoremstyle{remark}
\usepackage{enumitem}
\newtheorem{remark}{Remark}[section]
\numberwithin{equation}{section}

\makeatletter
\let\ps@pprintTitle\ps@plain
\makeatother
\begin{document}
\title{The Ayer–Strichartz Conjecture and Maximal Left Interval Densities of Linear Cantor Sets}
\author[hzau]{Jin CHEN}
\ead{cj@mail.hzau.edu.cn}
%\author[hzau]{Xin-Yu WANG}
%\ead{xinyuwang@webmail.hzau.edu.cn}

\address[hzau]{College of Informatics, Huazhong Agricultural University, Wuhan 430070, China.}


\begin{abstract}
In this paper, we study the maximal left interval density of the natural self-similar measure on a linear Cantor set of Hausdorff dimension strictly less than one, generated by finitely many orientation-preserving similarities satisfying the open set condition with an interval as the open set. We prove that every point attaining the maximal left interval density admits a non-decreasing symbolic coding that is eventually constant at the largest symbol. This yields a finite set of candidates with an explicit bound on the reduced coding length. For systems with three similarities, we establish the Ayer--Strichartz conjecture for arbitrary contraction ratios and reduce the computation of the maximal density to at most two explicitly determined candidates. We also show that the left interval densities attained on the Cantor set fill the entire interval between their minimum and maximum. Finally, we construct a family satisfying the strong separation condition, with Hausdorff dimension fixed at one half, for which the least maximizing exponent is unbounded.
\end{abstract}

\maketitle
\section{Introduction}

Let $m\geq2$ be an integer, and consider the iterated
function system
\[
S_j(x)=\rho_jx+b_j,\qquad j=1,\ldots,m,
\]
where $0<\rho_j<1$.
We assume that the intervals $S_j((0,1))$ are contained
in $(0,1)$, are pairwise disjoint, and are ordered from
left to right, with
\[
S_1(0)=0,\qquad S_m(1)=1.
\]
Thus adjacent basic intervals may meet at an endpoint.
Let $K$ be the attractor of this system.
Its Hausdorff dimension $s$ is the unique positive
solution of
\[
\sum_{j=1}^m\rho_j^s=1.
\]
Throughout the paper, we assume that $0<s<1$,
as in Ayer and Strichartz~\cite{AS99}.
Under the above separation assumption, this is
equivalent to $\sum_{j=1}^m\rho_j<1$.

Let $\mu$ be the natural self-similar probability
measure on $K$, characterized by
\[
\mu=\sum_{j=1}^m\rho_j^s\,\mu\circ S_j^{-1}.
\]
The open set condition implies that
$0<\mathcal H^s(K)<\infty$ and
\[
\mu=\frac{\mathcal H^s|_K}{\mathcal H^s(K)};
\]
see Hutchinson~\cite{H81} and the exposition in
\cite{BP2017}.
For every interval $J\subseteq[0,1]$ of positive
length, define its density by
\[
d(J):=\frac{\mu(J)}{|J|^s}.
\]
Interval densities play a central role in the exact
computation of Hausdorff measure, a problem studied
by Marion~\cite{M86} and Ayer and Strichartz~\cite{AS99}.
In particular,
\[
\frac{1}{\mathcal H^s(K)}
=
\sup\{d(J):J\subseteq[0,1]\text{ is an interval},
\ |J|>0\}.
\]
Computational investigations of self-similar
measures and their densities were developed by
Strichartz, Taylor and Zhang~\cite{STZ95}. Further density results for self-similar sets
under the open set condition were obtained by
Olsen~\cite{O08}, while Qiu~\cite{Q15} developed
density methods and exact measure computations
for a class of overlapping Cantor sets. 

In this paper, we focus on intervals with left
endpoint $0$ and write
\[
F(x):=\mu([0,x]),\qquad
d(x):=d([0,x])=\frac{F(x)}{x^s},
\qquad 0<x\leq1.
\]
Since $S_1(x)=\rho_1x$, self-similarity gives
\[
d(\rho_1x)=d(x),\qquad 0<x\leq1.
\]
Consequently, the maximum and minimum of $d$ on
$(0,1]$ are attained on the compact interval
$[\rho_1,1]$.
We denote them by
\[
d_{\max}:=\max_{0<x\leq1}d(x),
\qquad
d_{\min}:=\min_{0<x\leq1}d(x).
\]

Ayer and Strichartz~\cite[Theorem~2.3]{AS99}
established a finite-level reduction for the
computation of $d_{\max}$.
More precisely, put
\[
\rho_{\max}:=\max_{1\leq j\leq m}\rho_j,
\]
and let $n_{\mathrm{AS}}$ be the smallest non-negative
integer satisfying
\[
\rho_{\max}^{n_{\mathrm{AS}}(1-s)}
\leq \rho_1\rho_m^s.
\]
Their theorem shows that the maximal left interval
density is attained by an interval in the
$n_{\mathrm{AS}}$-th generation field.
Thus the computation can be reduced to finitely
many endpoints.
However, this reduction does not identify an
ordering constraint on the symbolic codings of
the maximizing points.
For systems with three similarities, their
numerical experiments led to the following
conjecture~\cite[p.~3727]{AS99}.

\begin{conjecture}\label{conj:1}
If $m=3$, then $d_{\max}$ is attained at
$x=S_2^k(1)$ for some integer $k\geq0$.
\end{conjecture}

By relating generalized Cantor-integers to interval
densities of homogeneous linear Cantor sets,
Chen and Wang~\cite{CW23} confirmed this conjecture
when all contraction ratios are equal.
In the three-map homogeneous case, they obtained
\[
d_{\max}
=
\max_{k\in\{0,1,2,3\}}d(S_2^k(1)).
\]
Their result is established under the assumption
of equal contraction ratios.
Related questions concerning Cantor-integers
and their distributions have also been studied
in \cite{CL22,CY26}. Their approach relies essentially on the common
contraction ratio: the correspondence with generalized
Cantor-integers uses a single base to encode the
uniform scaling of the homogeneous system.
For unequal contraction ratios, cylinder lengths
depend on the individual symbols, so this
correspondence is no longer directly available.

Our main result is a structural characterization
of the points attaining $d_{\max}$.
For arbitrary contraction ratios and any finite
number of similarities, we prove that every such
point admits a non-decreasing symbolic coding
that is eventually constant at the largest symbol.
This ordering property is stronger than the
existence of a maximizing endpoint at a finite
level.
In particular, it restricts the search to
compositions in which the maps occur in their
natural order.

\begin{theorem}\label{thm:main}
If $x\in(0,1]$ satisfies $d(x)=d_{\max}$, then
there exist non-negative integers
$k_1,\ldots,k_{m-1}$ such that
\[
x=S_1^{k_1}\circ S_2^{k_2}\circ\cdots
  \circ S_{m-1}^{k_{m-1}}(1).
\]
Furthermore, let $N$ be the smallest non-negative
integer satisfying
\begin{equation}\label{eqn:maximal_index}
\rho_{\max}^{N(1-s)}
<
\frac{\rho_1\rho_m^s}{s}.
\end{equation}
Then
\[
d_{\max}
=
\max_{\substack{
k_2,\ldots,k_{m-1}\in\mathbb Z_{\geq0}\\
k_2+\cdots+k_{m-1}\leq N}}
d\left(
S_2^{k_2}\circ\cdots
\circ S_{m-1}^{k_{m-1}}(1)
\right).
\]
When $m=2$, the empty sum is understood as zero
and the empty composition as the identity map,
so the right-hand side is $d(1)=1$.
\end{theorem}

The symbolic coding in Theorem~\ref{thm:main}
has the form
\[
1^{k_1}2^{k_2}\cdots
(m-1)^{k_{m-1}}m^\infty.
\]
The initial block of symbols $1$ can be removed
without changing the density.
We call $k_2+\cdots+k_{m-1}$ the reduced coding
length of this representation.
For $m\geq3$, the finite maximum in
Theorem~\ref{thm:main} involves at most
\[
\binom{N+m-2}{m-2}
\]
exponent tuples.

Theorem~\ref{thm:main} strengthens the finite-level
reduction of Ayer and Strichartz in two respects.
Its main contribution is the non-decreasing
coding structure of every maximizing point.
It also refines the depth estimate:
since $0<s<1$, the defining inequality for
$n_{\mathrm{AS}}$ implies
\[
\rho_{\max}^{n_{\mathrm{AS}}(1-s)}
<
\frac{\rho_1\rho_m^s}{s},
\]
and hence $N\leq n_{\mathrm{AS}}$.
The resulting candidate set is therefore
restricted both by depth and by the order of
the symbols.

The proof combines a supporting-line argument
with the self-similar recursion for $F$.
If $x_0$ maximizes $F(x)/x^s$, the strict concavity
of $x^s$ implies that $x_0$ uniquely maximizes
$F(x)-\lambda_0x$ for a suitable $\lambda_0>0$.
Maximizers of these linear functionals move
monotonically to the right as $\lambda$ decreases.
Under the inverse branches of the iterated
function system, the parameter is multiplied
by $\rho_j^{1-s}<1$.
Combining these observations yields the
non-decreasing symbolic coding.

For three similarities, the structural theorem
reduces the problem to the sequence
$\{d(S_2^k(1))\}_{k\geq0}$.
An elementary maximization then leaves at most
two candidate exponents.

\begin{corollary}\label{cor:three-map}
Suppose that $m=3$, and define
\[
\kappa
:=
\max\left\{
0,\,
\frac{
\log\left(
\frac{\rho_1^s(1-\rho_2-b_2)}
     {\rho_3^s b_2}
\right)
}{
(1-s)\log(1/\rho_2)
}
\right\}.
\]
Then
\[
d_{\max}
=
\max_{k\in\{
\lfloor\kappa\rfloor,\,
\lceil\kappa\rceil
\}}
d(S_2^k(1)).
\]
In particular, Conjecture~\ref{conj:1} holds.
\end{corollary}

The bound on the maximizing exponent cannot,
however, be chosen independently of the system.
In Section~5, we construct a family of three-map
systems satisfying the strong separation
condition, all with Hausdorff dimension $1/2$,
for which the least maximizing exponent tends
to infinity.
This contrasts with the uniform bound in the
homogeneous case described above.

We also consider the range of left interval
densities.
Feng~\cite{F03} obtained the formula
\[
d_{\min}
=
\min_{2\leq i\leq m}d(S_i(0)).
\]
Continuity and scaling invariance show that
$d((0,1])=[d_{\min},d_{\max}]$.
The additional issue is whether every value in
this interval is attained at a point of $K$.
Related interval-range results in homogeneous
settings appear in the work on Cantor-integers
of Chen and Wang~\cite{CW23} and
Cao and Yu~\cite{CY26}.
The following theorem establishes the
corresponding conclusion for the
non-homogeneous systems considered here.

\begin{theorem}\label{thm:density-range}
We have
\[
\{d(x):x\in K\setminus\{0\}\}
=
\{d(x):x\in(0,1]\}
=
[d_{\min},d_{\max}].
\]
\end{theorem}

The remainder of the paper is organized as follows.
Section~2 proves Theorem~\ref{thm:main}.
Section~3 derives Corollary~\ref{cor:three-map}.
Section~4 proves Theorem~\ref{thm:density-range}.
Finally, Section~5 shows that the least maximizing
exponent in the three-map case admits no uniform
upper bound.

\section{Proof of Theorem \ref{thm:main}}
Let
\[
D:=\max_{0<x\leq 1}d(x).
\]
By the blow-up principle (see \cite[Lemma 2.1]{AS99}),
we have
\[
\sup_{0<x\leq1}d(x)
=\max_{\rho_1\leq x\leq1}d(x).
\]
Since $d$ is continuous on the compact interval
$[\rho_1,1]$, the maximal left interval density
is always attained.
Since $F$ is constant on each connected component of
$[0,1]\setminus K$ and $x^s$ is strictly increasing,
every point attaining the maximum of $d$ belongs to $K$.

\medskip
\noindent
\textbf{Step 1. Maximal density points and linear functionals.}

For each $\lambda>0$, define
\[
L_\lambda(x):=F(x)-\lambda x,\qquad x\in[0,1].
\]
Let $x_0\in(0,1]$ be a point such that $d(x_0)=D$.
Then
\[
F(x)\leq Dx^s,\qquad x\in[0,1],
\]
with equality at $x=x_0$.

Since $0<s<1$, the function $x\mapsto x^s$ is
strictly concave on $[0,1]$. Hence
\[
x^s\leq x_0^s+sx_0^{s-1}(x-x_0),
\]
with equality if and only if $x=x_0$.
It follows that
\[
\begin{aligned}
F(x)
&\leq Dx^s\\
&\leq Dx_0^s+sDx_0^{s-1}(x-x_0)\\
&=F(x_0)+sDx_0^{s-1}(x-x_0).
\end{aligned}
\]
Setting
\[
\lambda_0:=sDx_0^{s-1},
\]
we obtain
\[
L_{\lambda_0}(x)\leq L_{\lambda_0}(x_0),
\qquad x\in[0,1].
\]
Thus $x_0$ is the unique maximizer of $L_{\lambda_0}$
on $[0,1]$.

\medskip
\noindent
\textbf{Step 2. Self-similarity and monotonicity of maximizers.}

For each $i\in\{1,\ldots,m\}$, put
\[
P_i:=\sum_{j=1}^{i-1}\rho_j^s,
\]
with the convention that $P_1=0$.
By the self-similarity and non-atomicity of $\mu$,
together with the pairwise disjointness of the
interiors of the basic intervals, we have
\[
\mu(S_j(A))=\rho_j^s\mu(A)
\]
for every Borel set $A\subseteq[0,1]$ and every
$j\in\{1,\ldots,m\}$.

Consequently,
\begin{align}
L_\lambda(S_i(y))
&=P_i+\rho_i^sF(y)-\lambda(\rho_i y+b_i)
\nonumber\\
&=P_i-\lambda b_i+
\rho_i^s L_{\lambda\rho_i^{1-s}}(y).
\label{eq:linear-recursion}
\end{align}

Suppose that $x=S_i(y)$ is a maximizer of $L_\lambda$
on $[0,1]$. Then, for every $t\in[0,1]$,
\[
L_\lambda(S_i(y))\geq L_\lambda(S_i(t)).
\]
It follows from \eqref{eq:linear-recursion} that
\[
L_{\lambda\rho_i^{1-s}}(y)
\geq L_{\lambda\rho_i^{1-s}}(t).
\]
Thus $y$ is a maximizer of
$L_{\lambda\rho_i^{1-s}}$ on $[0,1]$.

We next show that the maximizers of $L_\lambda$
are monotone with respect to $\lambda$.
More precisely, suppose that $\lambda>\lambda'>0$
and that $z$ and $z'$ are maximizers of $L_\lambda$
and $L_{\lambda'}$, respectively. Then
\[
F(z)-\lambda z\geq F(z')-\lambda z'
\]
and
\[
F(z')-\lambda'z'\geq F(z)-\lambda'z.
\]
Adding these two inequalities yields
\[
(\lambda-\lambda')(z'-z)\geq 0.
\]
Since $\lambda>\lambda'$, we conclude that
\begin{equation}
z\leq z'.
\label{eq:monotonicity}
\end{equation}

\medskip
\noindent
\textbf{Step 3. Monotone symbolic codings of maximal density points.}

Since $x_0\in K$, there exist sequences
$\{i_n\}_{n\geq 1}\subset\{1,\ldots,m\}$ and
$\{x_n\}_{n\geq 0}\subset K$ such that
\[
x_n=S_{i_{n+1}}(x_{n+1}),
\qquad n\geq 0.
\]
Whenever a point belongs to two adjacent basic intervals,
we choose the one with the smaller index.

Define recursively
\[
\lambda_{n+1}
:=\lambda_n\rho_{i_{n+1}}^{1-s},
\qquad n\geq 0.
\]
By \eqref{eq:linear-recursion} and induction,
$x_n$ is a maximizer of $L_{\lambda_n}$
on $[0,1]$ for every $n\geq 0$.

Since $0<\rho_i^{1-s}<1$ for every $i$,
we have
\[
\lambda_{n+1}<\lambda_n.
\]
Applying \eqref{eq:monotonicity}, we obtain
\[
x_n\leq x_{n+1},\qquad n\geq 0.
\]
We claim that
\begin{equation}
i_1\leq i_2\leq i_3\leq\cdots.
\label{eq:monotone-coding}
\end{equation}
Indeed, by the definition of the symbolic coding,
we have
\[
x_n\in S_{i_{n+1}}([0,1])
\quad\text{and}\quad
x_{n+1}\in S_{i_{n+2}}([0,1]).
\]
Suppose, to the contrary, that $i_{n+1}>i_{n+2}$.
Since the basic intervals are arranged from left to
right and have pairwise disjoint interiors, we obtain
\[
x_{n+1}
\leq b_{i_{n+2}}+\rho_{i_{n+2}}
\leq b_{i_{n+1}}
\leq x_n.
\]
Together with $x_n\leq x_{n+1}$, this implies that
\[
x_n=x_{n+1}
=b_{i_{n+2}}+\rho_{i_{n+2}}
=b_{i_{n+1}}.
\]
Thus $x_n$ belongs to both
$S_{i_{n+1}}([0,1])$ and $S_{i_{n+2}}([0,1])$,
which contradicts our convention of choosing the
smaller index whenever a point belongs to two
basic intervals. Hence $i_{n+1}\leq i_{n+2}$
for every $n\geq0$, proving
\eqref{eq:monotone-coding}.

Since
\[
\lambda_n
=\lambda_0\prod_{j=1}^{n}\rho_{i_j}^{1-s}
\leq\lambda_0\rho_{\max}^{n(1-s)},
\]
we have $\lambda_n\to 0$ as $n\to\infty$.

On the other hand, by the maximality of $x_n$
with respect to $L_{\lambda_n}$,
\[
F(x_n)-\lambda_nx_n
\geq F(1)-\lambda_n
=1-\lambda_n.
\]
Therefore,
\begin{equation}
F(x_n)\geq 1-\lambda_n(1-x_n)
\geq 1-\lambda_n.
\label{eq:distribution-bound}
\end{equation}
In particular, $F(x_n)\to 1$ as $n\to\infty$.

Since
\[
F(b_m)=1-\rho_m^s<1,
\]
we have $x_n>b_m$ for all sufficiently large $n$.
Consequently, $i_{n+1}=m$ for all sufficiently large $n$.

Combining this observation with
\eqref{eq:monotone-coding}, we conclude that
the symbolic coding of $x_0$ is of the form
\[
1^{k_1}2^{k_2}\cdots
(m-1)^{k_{m-1}}m^\infty,
\]
where $k_1,\ldots,k_{m-1}$ are non-negative integers.

Since $S_m$ is a contraction with the unique
fixed point $1$, we have
\[
\lim_{n\to\infty}S_m^n(b)=1
\]
for every $b\in[0,1]$.

Since the tail $m^\infty$ codes the fixed point $1$
of $S_m$, we obtain
\[
\begin{aligned}
x_0
&=\lim_{n\to\infty}
S_1^{k_1}\circ\cdots\circ
S_{m-1}^{k_{m-1}}\circ S_m^n(1)\\
&=S_1^{k_1}\circ\cdots\circ
S_{m-1}^{k_{m-1}}(1).
\end{aligned}
\]

Moreover, recall that $S_1(x)=\rho_1 x$, by the scaling invariance
\[d(S_1(x))=d(x),\] 
we have
\[
d(x_0)
=d\left(S_2^{k_2}\circ\cdots
\circ S_{m-1}^{k_{m-1}}(1)\right).
\]
Hence
\[
D=
\max_{k_2,\ldots,k_{m-1}\in\mathbb Z_{\geq 0}}
d\left(S_2^{k_2}\circ\cdots
\circ S_{m-1}^{k_{m-1}}(1)\right).
\]

\medskip
\noindent
\textbf{Step 4. An upper bound for the coding length.}

By the scaling invariance of $d$, we may choose
a maximal density point $x_0\in[\rho_1,1]$.
Then
\[
\lambda_0
=sDx_0^{s-1}
=\frac{sF(x_0)}{x_0}
\leq\frac{s}{\rho_1}.
\]
Consequently,
\[
\lambda_n
\leq\frac{s}{\rho_1}\rho_{\max}^{n(1-s)}.
\]

Let $N$ be the smallest non-negative integer satisfying \eqref{eqn:maximal_index},
Then $\lambda_N<\rho_m^s$.
It follows from \eqref{eq:distribution-bound} that
\[
F(x_N)\geq 1-\lambda_N
>1-\rho_m^s=F(b_m).
\]
Thus $x_N>b_m$, which implies that $i_{N+1}=m$.

By \eqref{eq:monotone-coding}, we have
\[
i_n=m,\qquad n\geq N+1.
\]
Therefore,
\[
k_1+\cdots+k_{m-1}\leq N.
\]
Removing the initial block of symbols $1$ does not
change the density, and hence
\[
D=
\max_{\substack{
k_2,\ldots,k_{m-1}\in\mathbb Z_{\geq 0}\\
k_2+\cdots+k_{m-1}\leq N}}
d\left(S_2^{k_2}\circ\cdots
\circ S_{m-1}^{k_{m-1}}(1)\right).
\]
This completes the proof of Theorem \ref{thm:main}.

\section{Proof of Corollary \ref{cor:three-map}}

By Theorem~\ref{thm:main}, we have
\[
\max_{0<x\leq 1}d(x)
=\max_{k\in\mathbb Z_{\geq 0}}d(S_2^k(1)).
\]
Let
\[
a:=\frac{b_2}{1-\rho_2}
\quad\text{and}\quad
A:=\frac{\rho_1^s}{1-\rho_2^s}.
\]
Since $a$ is the unique fixed point of $S_2$, we have
\[
S_2(x)-a=\rho_2(x-a).
\]
Iterating this identity yields
\[
S_2^k(x)-a=\rho_2^k(x-a).
\]
In particular,
\[
S_2^k(1)=a+(1-a)\rho_2^k
\]
for every non-negative integer $k$.

Iterating the identity
\[
F(S_2(x))=\rho_1^s+\rho_2^sF(x)
\]
and using $F(1)=1$, we obtain
\[
F(S_2^k(1))
=A+(1-A)\rho_2^{ks}.
\]
Consequently,
\[
d(S_2^k(1))
=\frac{A+(1-A)\rho_2^{ks}}
{\left(a+(1-a)\rho_2^k\right)^s}.
\]

Consider the function
\[
g(t):=\frac{A+(1-A)t^s}
{\left(a+(1-a)t\right)^s},
\qquad t>0.
\]
Clearly, $d(S_2^k(1))=g(\rho_2^k)$.

Since $0<a,A<1$ and $0<s<1$, it follows from
\cite[Lemma 3.1]{AS99} that $g$ is strictly increasing
on $(0,t_*]$ and strictly decreasing on $[t_*,+\infty)$,
where
\[
t_*:=
\left(\frac{a(1-A)}{A(1-a)}\right)^{1/(1-s)}.
\]

We distinguish two cases.

\medskip
\noindent
\textbf{Case 1.} $a\geq A$.

In this case, we have $t_*\geq 1$. Hence $g$ is
strictly increasing on $(0,1]$. Since $0<\rho_2<1$,
it follows that
\[
g(1)>g(\rho_2)>g(\rho_2^2)>\cdots.
\]
Consequently,
\[
\max_{k\in\mathbb Z_{\geq 0}}d(S_2^k(1))
=g(1)=1.
\]

\medskip
\noindent
\textbf{Case 2.} $a<A$.

In this case, we have $0<t_*<1$. Put
\[
\kappa_0:=\frac{\log t_*}{\log\rho_2}>0.
\]
Then
\[
\rho_2^{\lceil\kappa_0\rceil}
\leq t_*
\leq \rho_2^{\lfloor\kappa_0\rfloor}.
\]
Since $g$ is strictly increasing on $(0,t_*]$
and strictly decreasing on $[t_*,+\infty)$, we obtain
\[
\max_{k\in\mathbb Z_{\geq 0}}g(\rho_2^k)
=
\max_{k\in\{\lfloor\kappa_0\rfloor,
             \lceil\kappa_0\rceil\}}
g(\rho_2^k).
\]
Consequently,
\[
\max_{k\in\mathbb Z_{\geq 0}}d(S_2^k(1))
=
\max_{k\in\{\lfloor\kappa_0\rfloor,
             \lceil\kappa_0\rceil\}}
d(S_2^k(1)).
\]

Combining the two cases and setting
\[
\kappa:=\max\left\{0,
\frac{\log t_*}{\log\rho_2}\right\},
\]
we conclude that
\[
\max_{0<x\leq 1}d(x)
=
\max_{k\in\{\lfloor\kappa\rfloor,
             \lceil\kappa\rceil\}}
d(S_2^k(1)).
\]
Finally, by the definitions of $a$ and $A$ and the
identity $\rho_1^s+\rho_2^s+\rho_3^s=1$, we have
\[
\kappa
=\max\left\{
0,\frac{
\log\displaystyle\frac{\rho_1^s(1-\rho_2-b_2)}
{\rho_3^s b_2}
}{
(1-s)\log(1/\rho_2)
}
\right\}.
\]
This completes the proof of Corollary \ref{cor:three-map}.

\section{The proof of Theorem \ref{thm:density-range}}
Recall that $d$ is continuous on $(0,1]$ and satisfies
the scaling invariance
\[
d(S_1(x))=d(x),\qquad x\in(0,1].
\]
Consequently,
\[
\{d(x):x\in(0,1]\}
=
\{d(x):x\in[\rho_1,1]\}
=
[d_{\min},d_{\max}].
\]
It remains to show that
\[
\{d(x):x\in K\setminus\{0\}\}
=[d_{\min},d_{\max}].
\]

We first show that both $d_{\min}$ and $d_{\max}$
are attained at points in $K\setminus\{0\}$.

Since $F$ is constant on each connected component
$(a,b)$ of $[0,1]\setminus K$, we have
\[
d(x)=\frac{F(a)}{x^s},\qquad x\in[a,b].
\]
As $F(a)>0$, the function $d$ is strictly decreasing
on $[a,b]$. In particular,
\[
d(b)<d(x)<d(a),\qquad x\in(a,b).
\]
Hence neither the minimum nor the maximum of $d$
can be attained in $[0,1]\setminus K$.

Thus there exist $x_-,x_+\in K\setminus\{0\}$
such that
\[
d(x_-)=d_{\min}
\quad\text{and}\quad
d(x_+)=d_{\max}.
\]

Now fix an arbitrary
$\gamma\in(d_{\min},d_{\max})$.
Since $S_1(x)=\rho_1x$, we have
\[
S_1^n(x_-)\to0
\quad\text{as }n\to\infty.
\]
Moreover,
\[
S_1^n(x_-)\in K\setminus\{0\}
\quad\text{and}\quad
d(S_1^n(x_-))=d_{\min}
\]
for every $n\geq0$.

Replacing $x_-$ by $S_1^n(x_-)$ for some
sufficiently large $n$, we may assume that
\[
0<x_-<x_+.
\]
By the continuity of $d$ and the intermediate
value theorem, the set
\[
E_\gamma:=\{x\in[x_-,x_+]:d(x)=\gamma\}
\]
is non-empty and compact.

Let
\[
x_\gamma:=\min E_\gamma.
\]
We claim that $x_\gamma\in K$.

Suppose, to the contrary, that $x_\gamma\notin K$.
Then $x_\gamma$ belongs to a connected component
$(a,b)$ of $[0,1]\setminus K$.
Since $x_-,x_+\in K$, we have
\[
x_-\leq a<x_\gamma<b\leq x_+.
\]
By the strict monotonicity of $d$ on $[a,b]$,
we obtain
\[
d(a)>d(x_\gamma)=\gamma.
\]
On the other hand,
\[
d(x_-)=d_{\min}<\gamma.
\]
Therefore, by the intermediate value theorem,
there exists a point $z\in(x_-,a)$ such that
\[
d(z)=\gamma.
\]
This contradicts the definition of $x_\gamma$,
since
\[
z<a<x_\gamma.
\]

It follows that $x_\gamma\in K\setminus\{0\}$.
Since $\gamma\in(d_{\min},d_{\max})$ was arbitrary,
we conclude that
\[
[d_{\min},d_{\max}]
\subseteq\{d(x):x\in K\setminus\{0\}\}.
\]
The reverse inclusion is immediate from the
definitions of $d_{\min}$ and $d_{\max}$.
This completes the proof of Theorem \ref{thm:density-range}.

\section{Non-uniform Boundedness of the Coding Length}
\begin{proposition}\label{prop:unbounded-coding}
For every positive integer $M$, there exists a linear
Cantor set $K$ generated by three orientation-preserving
similarities satisfying the strong separation condition,
with $\dim_H K=1/2$, such that
\[
\max_{0<x\leq 1}d(x)
>
\max_{0\leq k\leq M}d(S_2^k(1)).
\]
In particular, there is no uniform upper bound for the
least non-negative integer $k$ for which $S_2^k(1)$
attains the maximal left interval density.
\end{proposition}

\begin{proof}
For each $\varepsilon\in(0,1/4)$, consider the IFS
consisting of the following three similarities:
\[
\begin{aligned}
S_1(x)&=\frac14x,\\
S_2(x)&=\left(\frac12-\varepsilon\right)^2x
         +\frac3{10},\\
S_3(x)&=\varepsilon^2x+1-\varepsilon^2.
\end{aligned}
\]
It is readily verified that the basic intervals
$S_i([0,1])$, $i=1,2,3$, are pairwise disjoint.
Hence the IFS satisfies the strong separation condition.

Moreover, since
\[
\frac12+\left(\frac12-\varepsilon\right)
+\varepsilon=1,
\]
the Hausdorff dimension of its attractor is $s=1/2$.

By Corollary~\ref{cor:three-map}, the maximal left
interval density is attained at $S_2^k(1)$, where
\[
k\in\{\lfloor\kappa_\varepsilon\rfloor,
       \lceil\kappa_\varepsilon\rceil\}
\]
and
\[
\kappa_\varepsilon
=\max\left\{
0,
\frac{
\log\displaystyle\frac{
\rho_1^s(1-\rho_2-b_2)
}{
\rho_3^s b_2
}
}{
(1-s)\log(1/\rho_2)
}
\right\}.
\]

Substituting
\[
\rho_1=\frac14,\qquad
\rho_2=\left(\frac12-\varepsilon\right)^2,
\qquad
\rho_3=\varepsilon^2,\qquad
b_2=\frac3{10},
\]
and $s=1/2$, we obtain
\[
\kappa_\varepsilon
=
\frac{
\log\displaystyle\frac{
\frac9{20}+\varepsilon-\varepsilon^2
}{
\frac35\varepsilon
}
}{
\log\displaystyle\frac1{\frac12-\varepsilon}
}.
\]
As $\varepsilon\to0^+$, the numerator tends to
$+\infty$, whereas the denominator tends to $\log 2$.
Therefore,
\[
\lim_{\varepsilon\to0^+}\kappa_\varepsilon=+\infty.
\]

Given any positive integer $M$, we may choose
$\varepsilon>0$ sufficiently small such that
\[
\lfloor\kappa_\varepsilon\rfloor>M.
\]
By the strict monotonicity of the auxiliary function
introduced in the proof of
Corollary~\ref{cor:three-map}, every integer $k$
maximizing $d(S_2^k(1))$ belongs to
\[
\{\lfloor\kappa_\varepsilon\rfloor,
  \lceil\kappa_\varepsilon\rceil\}.
\]
Consequently,
\[
\max_{0<x\leq 1}d(x)
>
\max_{0\leq k\leq M}d(S_2^k(1)).
\]
This completes the proof.
\end{proof}
\begin{remark}
In the homogeneous case, it was shown in \cite{CW23} that the maximal
left interval density of a linear Cantor set generated
by three similarities is attained at $S_2^k(1)$ for
some $k\in\{0,1,2,3\}$.
Proposition~\ref{prop:unbounded-coding} shows that
no such uniform bound exists in the non-homogeneous
case, even when the Hausdorff dimension is fixed and
the strong separation condition is satisfied.
\end{remark}

\section*{Disclosure of AI Use}
The author acknowledges the use of ChatGPT (OpenAI),
which suggested the key idea underlying the proof
of the main theorem.
The author independently and rigorously verified
all the mathematical arguments and results.
The author takes full responsibility for all aspects
of the final manuscript, including its mathematical
correctness and compliance with publication ethics.

\bibliographystyle{amsplain}
\bibliography{references}

@article{M86,
  author  = {Marion, J.},
  title   = {Mesure de {Hausdorff} d'un fractal
             {\`a} similitude interne},
  journal = {Ann. Sci. Math. Qu{\'e}bec},
  volume  = {10},
  pages   = {51--84},
  year    = {1986}
}

@article{AS99,
  author  = {Ayer, E. and Strichartz, R. S.},
  title   = {Exact {Hausdorff} measure and intervals
             of maximum density for {Cantor} sets},
  journal = {Trans. Amer. Math. Soc.},
  volume  = {351},
  number  = {9},
  pages   = {3725--3741},
  year    = {1999},
  doi     = {10.1090/S0002-9947-99-01982-0}
}

@article{CL22,
  author  = {Cao, C.-Y. and Li, H.-H.},
  title   = {Asymptotic behaviour of a class
             of {Cantor}-integers},
  journal = {Mathematica Applicata},
  volume  = {36},
  number  = {1},
  pages   = {258--264},
  year    = {2023}
}

@article{CY26,
  author  = {Cao, C.-Y. and Yu, J.},
  title   = {On the distribution of the {Cantor}-integers},
  journal = {Acta Math. Hungar.},
  volume  = {178},
  number  = {1},
  pages   = {1--26},
  year    = {2026},
  doi     = {10.1007/s10474-026-01588-w}
}

@article{F03,
  author  = {Feng, D.-J.},
  title   = {Exact packing measure of linear {Cantor} sets},
  journal = {Math. Nachr.},
  volume  = {248--249},
  pages   = {102--109},
  year    = {2003},
  doi     = {10.1002/mana.200310006}
}

@book{BP2017,
  author    = {Bishop, C. J. and Peres, Y.},
  title     = {Fractals in Probability and Analysis},
  series    = {Cambridge Studies in Advanced Mathematics},
  volume    = {162},
  publisher = {Cambridge University Press},
  address   = {Cambridge},
  year      = {2017}
}

@article{CW23,
  author  = {Chen, J. and Wang, X.-Y.},
  title   = {Generalized {Cantor}-integers and interval
             density of homogeneous {Cantor} sets},
  journal = {Fractals},
  volume  = {31},
  number  = {9},
  pages   = {2350099},
  year    = {2023},
  doi     = {10.1142/S0218348X23500998}
}

@article{H81,
  author  = {Hutchinson, J. E.},
  title   = {Fractals and self-similarity},
  journal = {Indiana Univ. Math. J.},
  volume  = {30},
  number  = {5},
  pages   = {713--747},
  year    = {1981},
  doi     = {10.1512/iumj.1981.30.30055}
}

@article{Q15,
  author  = {Qiu, H.},
  title   = {Exact {Hausdorff} and packing measures
             of {Cantor} sets with overlaps},
  journal = {Ergodic Theory Dynam. Systems},
  volume  = {35},
  number  = {8},
  pages   = {2632--2668},
  year    = {2015},
  doi     = {10.1017/etds.2014.48}
}

@article{STZ95,
  author  = {Strichartz, R. S. and Taylor, A.
             and Zhang, T.},
  title   = {Densities of self-similar measures
             on the line},
  journal = {Experiment. Math.},
  volume  = {4},
  number  = {2},
  pages   = {101--128},
  year    = {1995},
  doi     = {10.1080/10586458.1995.10504313}
}

@article{O08,
  author  = {Olsen, L.},
  title   = {Density theorems for {Hausdorff} and
             packing measures of self-similar sets},
  journal = {Aequationes Math.},
  volume  = {75},
  number  = {3},
  pages   = {208--225},
  year    = {2008},
  doi     = {10.1007/s00010-007-2917-3}
}

\end{document}